\documentclass[ECP,preprint]{ejpecp}

\usepackage{xcolor}
\usepackage{listings}
\usepackage{upquote}

\newcommand{\tr}{\operatorname{tr}}
\newcommand{\E}{\mathbb E}
\newcommand{\PP}{\mathbb P}

\SHORTTITLE{Sharp tail bounds for sub-Gaussian matrices}
\TITLE{Sharp tail bounds for the extreme singular values \\
of sub-Gaussian matrices}
\AUTHORS{%
  Marcus~Webb\footnote{Department of Mathematics, The University of Manchester, Manchester M13 9PL, United Kingdom.}%
    \footnote{Corresponding author. \EMAIL{marcus.webb@manchester.ac.uk}}
  \and
  Morgan~Lynch-Davies\footnotemark[1]%
}
\AMSSUBJ{60B20}
\AMSSUBJSECONDARY{60E15}
\hypersetup{
  pdftitle={Sharp tail bounds for the extreme singular values of sub-Gaussian matrices},
  pdfauthor={Marcus Webb and Morgan Lynch-Davies}
}

\DOI{}
\YEAR{2026}

\ABSTRACT{We study the extreme singular values of a random matrix with independent (but not necessarily identically distributed), centred, isotropic, sub-Gaussian rows. If the matrix is $m \times n$ and the rows have sub-Gaussian norm at most $K$, our key result is a tail bound with sharp, explicit leading thresholds $\sqrt{m} \pm K \sqrt{n}$, corrections of order $K\log(eK)$ and fluctuations of order $K\sqrt{\log(eK)}$. Each tail has failure probability at most $e^{-t^2/2}$. For fixed $K$, the condition $\liminf_{n\to\infty}m/n>K^2$ guarantees that the condition numbers are almost surely eventually bounded. In addition, we supply a Lean formalization of a computer-assisted proof with optimised constants, available at \url{www.github.com/marcusdavidwebb/SubGaussianTailBounds}.
}

\begin{document}

\section{Introduction}
In this paper we present improved probabilistic bounds on the extreme singular values of a random matrix $A\in\mathbb R^{m\times n}$ ($m\geq n$) whose rows are independent, centred, isotropic (by which we mean that the covariance matrix is $I_n$) and sub-Gaussian. Our primary motivation is to derive error bounds for randomised numerical linear algebra algorithms involving sub-Gaussian sketches \cite{lynch-davies2026sketching,halko2011finding,saibaba2025randomized,epperly2026randomized}, but the results are of broader interest in the study of random matrices and high-dimensional probability \cite{jeong2022subgaussian, vershynin2018high}. From a computational perspective, certain sub-Gaussian matrices such as Rademacher ($\pm 1$ with equal probability) and sparse Rademacher are cheaper to generate, store and apply than standard Gaussian matrices, for which the theory is currently most well developed \cite{garivier2025sparsity}. Tail bounds on the singular values can be interpreted as a Johnson--Lindenstrauss Theorem for sub-Gaussian oblivious subspace embeddings \cite{matouvsek2008variants}, or as a bound on the condition number of $A$, which is directly relevant to randomised preconditioning \cite{avron2010blendenpik, martinsson2020randomized,meier2024sketch}.

The 2001 Davidson--Szarek Theorem \cite{davidson2001local} gives sharp tail bounds for the extreme singular values of a Gaussian matrix. Specifically, if $G \in \mathbb{R}^{m\times n}$ has independent, centred, isotropic, Gaussian rows, then for every $t\geq0$ the singular values of $G$ satisfy
\begin{equation*}
 \mathbb P\left[
  \sqrt{m}
  -\sqrt{n}- t \leq \sigma_{\min}(G) \leq \sigma_{\max}(G)\leq\sqrt{m}
  +\sqrt{n}+ t
 \right] \geq  1 - 2e^{-t^2/2}.
\end{equation*}
This beautiful result has since been extended to the sub-Gaussian case: let $K\geq1$ be an upper bound for the sub-Gaussian norms of the rows (defined below). For every $t\geq0$, results of the form
\begin{equation*}
 \mathbb P\left[
  \sqrt{m}
  -C_K(\sqrt{n}+ t) \leq \sigma_{\min}(A) \leq \sigma_{\max}(A)\leq\sqrt{m}
  +C_K(\sqrt{n}+ t)
 \right]\geq  1 - 2e^{-t^2/2}.
\end{equation*}
hold with a universal, but unspecified, constant $C_K$ that depends only on $K$.

The earliest result of this form is due to Vershynin in 2012 \cite[Theorem~5.39]{vershynin2012introduction}, \cite[Theorem~4.6.1]{vershynin2018high}, building on the earlier work of Klartag, Mendelson, Pajor and Tomczak-Jaegermann (\cite[Corollary~2.7]{mendelson2007reconstruction} required identically distributed rows and \cite[Theorem~4.1]{klartag2005empirical} was less specific on the probabilities and dependence on $K$). In 2022, Jeong, Li, Plan and Y\i lmaz \cite[Corollary~1.2]{jeong2022subgaussian} improved the dependence to $C_K = \mathcal{O}(K\sqrt{\log(K)})$ and provided an example to show that this functional dependence is optimal \cite[Proposition~4.5]{jeong2022subgaussian}. 

However, there is a subtlety to this notion of optimality: the following new theorem shows that if we separate the bound into the form $D_K \sqrt{n} + E_K + F_K t$, then in fact we can take $D_K = K$, which improves upon the asymptotic dependence on $K$ proved by Jeong et al. without any unresolved constants. This choice of $D_K$ is shown to be optimal by a construction of Vershynin~\cite{vershynin2012introduction}.

Removing the hidden constant requires us to fix a definition of sub-Gaussian norm, of which several equivalent conventions are used \cite[Section~2.5]{vershynin2018high}. We use the moment generating function (MGF) convention: for a centred real random variable $Y$, define
\[
 \|Y\|_{\mathrm{sg}}
 :=\inf\left\{k\geq0:
       \mathbb E[e^{\lambda Y}]\leq e^{k^2\lambda^2/2}
       \text{ for every }\lambda\in\mathbb R\right\},
\]
and for a centred random vector $X\in\mathbb R^n$, set $\|X\|_{\mathrm{sg}}:=\sup_{v\in \mathbb{S}^{n-1}}\|\langle X,v\rangle\|_{\mathrm{sg}}$.

\begin{theorem}\label{thm.main}
There are universal constants $\alpha,\beta,\gamma,\delta\geq 0$ with the following property. Let $A\in\mathbb R^{m\times n}$ ($m\geq n$), have independent, centred, isotropic rows $a_i \in \mathbb{R}^n$ satisfying $\|a_i\|_{\mathrm{sg}}\leq K$ for some $K\geq1$. Set $L=\log(eK)$. Then, for every $t\geq0$,
\begin{align}
 \mathbb P\left[
  \sigma_{\min}(A)\leq\sqrt{m}
  -K\sqrt{n}-\alpha KL-\beta K\sqrt L\,t
 \right]&\leq e^{-t^2/2},
 \label{eq:singular-value-lower}\\
 \mathbb P\left[
  \sigma_{\max}(A)\geq\sqrt{m}
  +K\sqrt{n}+\gamma KL+\delta K\sqrt L\,t
 \right]&\leq e^{-t^2/2}.
 \label{eq:singular-value-upper}
\end{align}
\end{theorem}

The proof of Theorem~\ref{thm.main} is given in Sections~\ref{sec:proofofmain} and \ref{sec.lemma1}. In addition, we provide a Lean formalisation that is faithful to this proof, and a formalisation of a computer-assisted proof that establishes explicit values of $\alpha,\beta,\gamma,\delta$. Specifically,
\begin{equation}\label{eq:explicit-constants}
 (\alpha,\beta,\gamma,\delta)=(2.45,1.58,1.94,1.12)
\end{equation}
is admissible for all $K \geq 1$, and when $K=1$, we can instead take
\begin{equation}\label{eq:K-one-constants}
 (\alpha,\beta,\gamma,\delta)=(0.42,1.12,0,1).
\end{equation}
The $\beta$'s and $\delta$'s are optimal to two decimal places. The human-written Lean statement and AI-generated Lean formalisations are available in the GitHub repository \url{https://github.com/marcusdavidwebb/SubGaussianTailBounds}. The $\alpha$'s and $\gamma$'s are likely not optimal, and contributors are welcome to improve upon them and submit a Pull Request to the repository (subject to verification by the repository's owner). Contributions that change the nature of the theorem may be considered for addition to the repository by creating an Issue; for instance, it appears that better constants hold for $t$ greater than a certain threshold.

An immediate corollary of Theorem \ref{thm.main} is a precise statement on the estimated condition number of $A$ as $n \to \infty$. The (2-norm) condition number of $A$ is $\kappa_2(A)=\sigma_{\max}(A)/\sigma_{\min}(A)$, with $\kappa_2(A)=\infty$ when $A$ is rank deficient.

\begin{corollary}
Let $(A_n)_{n\geq1}$ be a sequence of random matrices with $A_n\in\mathbb R^{m(n)\times n}$ satisfying the hypotheses of Theorem \ref{thm.main} for a fixed $K\geq1$. If $m/n\to\varrho>K^2$, then
\begin{equation}\label{eq:conditioning-limit}
 \limsup_{n\to\infty}\kappa_2(A_n)\leq\frac{\sqrt\varrho+K}{\sqrt\varrho-K}
 \qquad\text{almost surely}.
\end{equation}
\begin{proof}
Take $t=n^{1/4}$ in Theorem \ref{thm.main}. The joint failure probability is at most $2e^{-\sqrt{n}/2}$, which is summable. By the Borel--Cantelli lemma, both singular value bounds hold for all sufficiently large $n$ almost surely. The lower and upper thresholds, divided by $\sqrt{n}$, tend to $\sqrt \varrho-K>0$ and $\sqrt \varrho+K$, respectively, giving the result.
\end{proof}
\end{corollary}

\subsection{Sharpness of coefficients}
\label{sec:edge-sharpness}

The sharpness of $\sqrt m \pm K \sqrt n$ follows from Vershynin's selector construction \cite[Remark~5.42]{vershynin2012introduction}. For fixed $K\ge1$, take $a_i=K \, \chi_i  \, b_i$, where $\chi_i \sim \mathrm{Bernoulli}(K^{-2})$ and $b_i\sim N(0,I_n)$, all independent. These rows are centred and isotropic. Furthermore, $\|a_i\|_{\mathrm{sg}} = K$, since for every $x \in \mathbb{S}^{n-1}$,
\[
 \mathbb E[e^{\lambda\langle x,a_i\rangle}]
 =1-K^{-2} +K^{-2} e^{K^2\lambda^2/2} \leq e^{K^2\lambda^2/2},
\]
and the coefficient $K^2/2$ in the exponent is optimal, as can be seen by letting $|\lambda|\to\infty$.

Suppose $m/n\to\varrho$ and let $Z_m=\sum_{i=1}^m\chi_i$. By the law of large numbers, $Z_m/n\xrightarrow{\PP}\varrho/K^2$. If $\varrho<K^2$, then $\PP[Z_m<n]\to1$, so $A_n$ is rank deficient with probability tending to one.

Now suppose $\varrho>K^2$. Deleting the zero rows of $A_n$ leaves $A_n^TA_n$ unchanged. Conditional on $Z_m=k$, the remaining matrix has the law of $K$ times a standard $k\times n$ Gaussian matrix, since the $b_i$ are independent of the $\chi_i$.

By Chebyshev's inequality, $|Z_m-m/K^2|\leq n^{3/4}$ with probability tending to one. For any fixed tolerance, the conditional probability of a deviation from either limit below tends to zero uniformly over row counts $k$ in this range. Indeed, if we choose $k$ to maximise this probability for each $n$, we still have $k/n\to\varrho/K^2>1$, so the Gaussian Bai--Yin law \cite[Theorem~5.31]{vershynin2012introduction} applies. Averaging over $Z_m$ gives
\[
 \frac{\sigma_{\min}(A_n)}{\sqrt n}\xrightarrow{\PP}\sqrt\varrho-K,
 \qquad
 \frac{\sigma_{\max}(A_n)}{\sqrt n}\xrightarrow{\PP}\sqrt\varrho+K.
\]
Thus both leading terms in Theorem~\ref{thm.main} are sharp. 

On the other hand, the $KL$ terms in Theorem~\ref{thm.main} appear to be suboptimal compared to the $K\sqrt{L}$ dependence discussed by Jeong et al.~\cite{jeong2022subgaussian}. They reflect a choice in the final step of our proof: we arrive at the term $d=K\sqrt{n+2C_0L\sqrt n}$, where $C_0$ is a universal constant, and then bound it using Bernoulli's inequality to get $K\sqrt{n}+C_0KL$. If, instead, we use the inequality $\sqrt{x+y} \leq \sqrt{x} + y^{1-\theta} x^{\theta-1/2}$ for $x,y>0$ and $0\le\theta\le 1/2$, we get
\begin{equation}\label{eq:dimension-interpolation}
 d \leq K\sqrt{n} + 2C_0KL^{1-\theta}n^{\theta/2}.
\end{equation}
The case $\theta=1/2$ gives a correction of order $K\sqrt L\,n^{1/4}$, which, as Jeong et al. showed, is optimal for large $K$ and fixed $n$. In the large-$n$ regime the choice $\theta = 0$ is optimal, yielding Theorem~\ref{thm.main}.

\section{Proof of Theorem~\ref{thm.main}}\label{sec:proofofmain}

The proof of Theorem~\ref{thm.main} adapts the resolvent barrier method of Batson, Spielman and Srivastava~\cite{batson2012twice}, as developed for random covariance matrices by Srivastava and Vershynin~\cite{srivastava2013covariance}. The key technical lemma is the following, which is proved in Section~\ref{sec.lemma1}. The novel feature that leads to the precise $\sqrt{m} \pm K\sqrt{n}$ edges is the coefficient of $1$ in front of $\tr(R)$ in the condition $\tr(R) + C_0 L \|R\|_F \leq \varepsilon$.

\begin{lemma}\label{lem:mgf_bound}
There is a universal constant $C_0>0$ with the following property. Let $n\ge1$ and let $a\in\mathbb R^n$ be a centred, isotropic random vector with $\|a\|_{\mathrm{sg}}\le K$, where $K\ge1$ and $L=\log(eK)$, and let $R\in\mathbb R^{n\times n}$ be deterministic and positive definite. For each realization of $a$, define the shifts $\Delta_-, \Delta_+ \geq 0$ as the unique values satisfying
\begin{align}\label{eqn:Deltaconditions}
 \mathrm{tr}\left[(R^{-1}+aa^T-\Delta_-I)^{-1}\right]&=\mathrm{tr}(R),
 &R^{-1}+aa^T-\Delta_-I&\succ0,\\
 \mathrm{tr}\left[(R^{-1}-aa^T+\Delta_+I)^{-1}\right]&=\mathrm{tr}(R),
 &R^{-1}-aa^T+\Delta_+I&\succ0.
\end{align}
Suppose that $\mathrm{tr}(R)+C_0L\|R\|_F\le\varepsilon$ for some $\varepsilon>0$. Then, for either choice of sign and every $0\le\lambda\le1/(C_0K^2L)$,
\begin{equation}\label{eqn:shift-mgf}
 \mathbb E \left[\exp\!\left(\pm\lambda\left((1\mp K^2\varepsilon)\Delta_\pm-1\right)\right)\right]
 \le \exp(C_0K^2L\lambda^2).
\end{equation}
\end{lemma}
    
    \begin{proof}[Proof of Theorem \ref{thm.main}]
        Let $H_0=0$ and $H_k=H_{k-1}+a_ka_k^T$ for $1\le k\le m$. Since $H_m=A^TA$, the extreme eigenvalues of $H_m$ are the squares of the extreme singular values of $A$. We first construct a lower barrier $\ell_k<\lambda_{\min}(H_k)$ in detail and then adapt the construction to the upper tail by an analogous argument.

        \paragraph{Constructing the barriers \texorpdfstring{$\ell_k,u_k$}{ell\_k, u_k}.}
        Fix $\varepsilon>0$, take $C_0$ from Lemma~\ref{lem:mgf_bound} and write $\Phi(R)=\tr(R)+C_0L\|R\|_F$. At step $k$ we require for the lower barrier $\ell_k$ that
        \[
            R_k=(H_k-\ell_k I)^{-1}\succ0,\qquad \Phi(R_k)\le\varepsilon.
        \]
        The first condition keeps $\ell_k$ below the spectrum of $H_k$. For $k<m$, the second lets us apply the lemma to $R_k$ and the next independent row $a_{k+1}$. 
        We start with
        \[
            \ell_0=-\frac{n+C_0L\sqrt n}{\varepsilon},\qquad
            R_0=-\ell_0^{-1}I,
        \]
        so that $\Phi(R_0)=\varepsilon$. For $u_k$, we instead require that $R_k=(u_kI - H_k)^{-1} \succ 0$ and take $u_0 = \frac{n+C_0L\sqrt{n}}{\varepsilon}$.

        When we add $a_ka_k^T$, we first raise the barrier by the shift $\Delta_{k,-}$ from Lemma~\ref{lem:mgf_bound} with $R=R_{k-1}$ and $a=a_k$. By \eqref{eqn:Deltaconditions},
        \[
            \hat R_k=\bigl(H_k-(\ell_{k-1}+\Delta_{k,-})I\bigr)^{-1}\succ0,
            \qquad \tr(\hat R_k)=\tr(R_{k-1}).
        \]
        Although the trace is unchanged, the Frobenius norm may have increased. We therefore allow a downward correction $\omega_k$ and set
        \[
            \ell_k=\ell_{k-1}+\Delta_{k,-}-\omega_k,\qquad
            R_k=(\hat R_k^{-1}+\omega_k I)^{-1}\succ0.
        \]
        We take the least $\omega_k\ge0$ for which $\Phi(R_k)\le\varepsilon$. This is zero if $\Phi(\hat R_k)\le\varepsilon$. Otherwise it is the unique value giving equality, since $\Phi((\hat R_k^{-1}+\omega I)^{-1})$ decreases continuously to zero as $\omega$ increases.

        Putting this all together, we have that
        \[
            \sigma_{\min}(A)^2 = \lambda_{\min}(H_m) > \ell_m
            =\ell_0+\sum_{k=1}^m\Delta_{k,-}-\sum_{k=1}^m\omega_k,
        \]
        and by similar reasoning on the upper barrier, this time using $u_k=u_{k-1}+\Delta_{k,+}+\omega_k$ with the same definition of $\omega_k$,
        \[
            \sigma_{\max}(A)^2 = \lambda_{\max}(H_m) < u_m
            =u_0+\sum_{k=1}^m\Delta_{k,+}+\sum_{k=1}^m\omega_k.
        \]

        \paragraph{Bounding $\sum_k \omega_k$.} 
        We adapt the argument of Chafa\"i and Tikhomirov \cite[Lemmas~3.5 and~4.7]{chafai2018convergence} for bounding the total cost of their regularity shifts. Let $\tau_k=\tr(R_k)$ and $b_k=\varepsilon-\tau_k \in (0,\varepsilon)$ by the construction of $R_k$. In both the upper and lower case, $R_k^{-1} = \hat R_k^{-1}+\omega_kI$.
        Since $\tr(\hat R_k)=\tau_{k-1}$, the resolvent identity and then $\hat R_k\succeq R_k$ gives
        \[
            \tau_{k-1}-\tau_k
            =\omega_k\tr(\hat R_k R_k)
            \ge\omega_k\|R_k\|_F^2.
        \]
        
        If $\omega_k \neq 0$, then it is chosen so that $\tau_k + C_0L \|R_k\|_F = \varepsilon$, so $b_k=C_0L\|R_k\|_F$. Hence $\omega_k \|R_k\|_F^2 = \omega_k b_k^2/(C_0L)^2$. If $\omega_k = 0$ then this holds trivially. Since $b_{k-1}\le b_k$, we obtain
        \[
            \omega_k
            \le\frac{(C_0L)^2(\tau_{k-1}-\tau_k)}{b_{k-1}b_k}
            =(C_0L)^2\left(\frac{1}{b_{k-1}}-\frac{1}{b_k}\right).
        \]
        Summing and using $b_m\le\varepsilon$ and $b_0=C_0L\varepsilon/(\sqrt n+C_0L)$ yields
        \[
            \sum_{k=1}^m\omega_k
            \le (C_0L)^2\left(\frac{1}{b_0}-\frac{1}{\varepsilon}\right)
            =\frac{C_0L\sqrt n}{\varepsilon}.
        \]

        \paragraph{Bounding $\sum_k \Delta_{k,-}$.} 
        Let $\mathcal F_k=\sigma(a_1,\ldots,a_k)$ and $\xi_k=1-(1+K^2\varepsilon)\Delta_{k,-}$.
        Set $S_j=\sum_{k=1}^j\xi_k$. Since $S_{j-1}$ and $R_{j-1}$ are $\mathcal F_{j-1}$-measurable and $a_j$ is independent of $\mathcal F_{j-1}$, Lemma~\ref{lem:mgf_bound} gives, for $0<\lambda\le 1/(C_0K^2L)$,
        \[
            \E[e^{\lambda S_j}]
            =\E\!\left[e^{\lambda S_{j-1}}\E[e^{\lambda\xi_j}\mid\mathcal F_{j-1}]\right]
            \le e^{C_0K^2L\lambda^2}\E[e^{\lambda S_{j-1}}].
        \]
        Iterating from $S_0=0$ and applying Markov's inequality, we obtain
        \[
            \PP[S_m\ge x]\le e^{-\lambda x}\E[e^{\lambda S_m}]
            \le e^{-\lambda x+mC_0K^2L\lambda^2},\qquad x>0.
        \]
        For $0<r\le\sqrt m/2$, taking $x=2\sqrt m\,r$ and $\lambda=r/(C_0K^2L\sqrt m)\le 1/(2C_0K^2L)$ yields
        \[
            \PP\left[\sum_{k=1}^m\Delta_{k,-}\le\frac{m-2\sqrt m\,r}{1+K^2\varepsilon}\right]
            \le e^{-r^2/(C_0K^2L)}.
        \]
        For $r>\sqrt m/2$ the event is empty since $\sum_{k=1}^m\Delta_{k,-}\ge0$.

        \paragraph{The lower tail.}
        The case $t=0$ is immediate. For $t>0$ put
        \[
            r=K\sqrt{\frac{C_0L}{2}}\,t,\qquad d=K\sqrt{n+2C_0L\sqrt n}.
        \]
        Then $e^{-r^2/(C_0K^2L)}=e^{-t^2/2}$. The term $C_0L\sqrt n/\varepsilon$ occurs twice, once in the initial distance of the barrier from zero and once in the bound on the corrections. Thus
        \[
            -\ell_0+\sum_{k=1}^m\omega_k
            \le\frac{n+C_0L\sqrt n}{\varepsilon}
               +\frac{C_0L\sqrt n}{\varepsilon}
            =\frac{d^2}{K^2\varepsilon}.
        \]
        Combining this with the bound on $\sum_{k=1}^m\Delta_{k,-}$ gives, with probability at least $1-e^{-t^2/2}$,
        \[
            \sigma_{\min}(A)^2>
            \frac{m-2\sqrt m\,r}{1+K^2\varepsilon}-\frac{d^2}{K^2\varepsilon}.
        \]
        We claim that $\sigma_{\min}(A)>\sqrt m-d-2r$ with this probability. This is automatic if $\sqrt m-d-2r<0$, so assume $\sqrt m-d\ge2r>0$. We choose $\varepsilon$ to maximise $m/(1+K^2\varepsilon)-d^2/(K^2\varepsilon)$. Differentiating with respect to $K^2 \varepsilon$ and setting to zero gives
        \[
            K^2\varepsilon=\frac{d}{\sqrt m-d},\qquad
            \frac{\sqrt m}{1+K^2\varepsilon}=\frac{d}{K^2\varepsilon}=\sqrt m-d.
        \]
        Substitution yields
        \[
            \sigma_{\min}(A)>
            \sqrt{(\sqrt m-d)(\sqrt m-d-2r)} \ge \sqrt m-d-2r.
        \]

        \paragraph{The upper tail.}
        For this bound we choose $\varepsilon\in(0,1/K^2)$ separately. Recall the definitions in the upper case $u_0=(n+C_0L\sqrt n)/{\varepsilon}$ and $R_k=(u_k I-H_k)^{-1}$. We have that
        \[
        \sigma_{\max}(A)^2 = \lambda_{\max}(H_m) < u_m
            =u_0+\sum_{k=1}^m\Delta_{k,+}+\sum_{k=1}^m\omega_k.
        \]

        In contrast to the lower tail, \emph{both} the shift and the correction raise the barrier. The same telescoping argument as before gives $\sum_{k=1}^m\omega_{k}\le C_0L\sqrt n/\varepsilon$. Thus we have
        \[
            \sigma_{\max}(A)^2<u_m\le \sum_{k=1}^m\Delta_{k,+}+\frac{d^2}{K^2\varepsilon}.
        \]
        The same iteration with $\xi_k^+=(1-K^2\varepsilon)\Delta_{k,+}-1$ gives, for all $x > 0$ and $0<\lambda\le1/(C_0K^2L)$,
        \[
            \PP\left[(1-K^2\varepsilon)\sum_{k=1}^m\Delta_{k,+}-m\ge x\right]
            \le e^{-\lambda x+mC_0K^2L\lambda^2}.
        \]
        Here we need a choice of $\lambda$ that stays in range for arbitrarily large $r$. Put $s=\sqrt m+r$ and take $x=s^2-m$ and $\lambda=r/(C_0K^2Ls)<1/(C_0K^2L)$. Then
        \[
            -\lambda x+mC_0K^2L\lambda^2
            =-\frac{r^2}{C_0K^2L}\left(1+\frac{\sqrt m\,r}{s^2}\right)
            \le-\frac{t^2}{2}.
        \]
        Hence $(1-K^2\varepsilon)\sum_{k=1}^m\Delta_{k,+}<s^2$ with probability at least $1-e^{-t^2/2}$. On this event,
        \[
            \sigma_{\max}(A)^2<\frac{s^2}{1-K^2\varepsilon}+\frac{d^2}{K^2\varepsilon}.
        \]
        Choosing $K^2\varepsilon=d/(s+d)$ minimises the right-hand side and gives $(s+d)^2$. We conclude that $\sigma_{\max}(A)<\sqrt m+d+r$.
        \paragraph{Conclusion.}
        Bernoulli's inequality gives $d = K\sqrt{n+2C_0L\sqrt n} \leq  K\sqrt{n} + C_0 K L$. Since $r = \sqrt{C_0/2} K \sqrt{L} t$, the bounds we obtained for the extreme singular values in terms of $d$ and $r$ imply the desired inequalities \eqref{eq:singular-value-lower} and \eqref{eq:singular-value-upper} with $\alpha=\gamma=C_0$, $\beta=\sqrt{2C_0}$ and $\delta=\sqrt{C_0/2}$.
    \end{proof}   

\section{Proof of Lemma~\ref{lem:mgf_bound}}\label{sec.lemma1}

First we argue that the shifts $\Delta_\pm$ are well defined and depend continuously on $a$. For $s=0$ we have $\tr((R^{-1}+aa^T-sI)^{-1})\leq\tr(R)$. As $s$ increases to $\lambda_{\min}(R^{-1}+aa^T)$, this trace increases strictly and continuously to infinity, so there exists a unique nonnegative value of $s$ to take for $\Delta_-$. Similarly, $\tr((R^{-1}-aa^T+sI)^{-1})$ decreases strictly and continuously from infinity to zero as $s$ increases from $-\lambda_{\min}(R^{-1}-aa^T)$ to infinity. The unique value $\Delta_+$ at which this trace equals $\tr(R)$ is nonnegative, since for $s<0$ in this interval we have $0\prec R^{-1}-aa^T+sI\prec R^{-1}$. Both traces have nonzero derivative with respect to $s$, so continuity with respect to $a$ follows from the implicit function theorem.

In this section, we find it convenient to use $\lesssim$ to denote an inequality up to a universal constant independent of $m,n$ and $K$. We write $\|Y\|_{\psi_1}=\inf\{s>0:\E[e^{|Y|/s}]\leq2\}$ for the sub-exponential (Orlicz) norm of $Y$ \cite{vershynin2018high}. Define the nonnegative random variable
\begin{equation}\label{eqn:defU}
    U=a^TR^2a/\|R\|_F^2.
\end{equation}
Note that $\E[U]=1$ by isotropy. Also, $\|U\|_{\psi_1}\lesssim K^2$ by the following argument. Since $\tr(R^2)=\|R\|_F^2$, diagonalising $R^2$ expresses $U$ as a convex combination of squares $\langle a,v\rangle^2$ with $\|v\|_2=1$. By Vershynin~\cite[Proposition~2.5.2 and Lemma~2.7.6]{vershynin2018high}, $\|\langle a,v\rangle^2\|_{\psi_1}\lesssim\|\langle a,v\rangle\|_{\mathrm{sg}}^2\leq K^2$ for each such $v$. The triangle inequality therefore gives $\|U\|_{\psi_1}\lesssim K^2$.

Define the nonnegative random variables
\begin{align*}
    X_+&=(1-K^2\varepsilon)_+\max\left\{\Delta_+,\frac{U}{1-\tfrac12 K^2\varepsilon}\right\},\\
    X_-&=(1+K^2\varepsilon)\min\left\{\Delta_-,\frac{U}{1+\tfrac12 K^2\varepsilon}\right\},
\end{align*}
where $X_+$ is understood to be zero whenever $K^2\varepsilon\geq1$. The cap on $X_-$ controls its tail even when $1+K^2\varepsilon$ is large, since $X_-\leq2U$. The choice of this cap and the corresponding floor on $X_+$ will become clear when we compare the shifts with $U$. Since $(1-K^2\varepsilon)\Delta_+\leq X_+$ and $(1+K^2\varepsilon)\Delta_-\geq X_-$, Lemma~\ref{lem:mgf_bound} is proved if we can show that
\begin{equation}\label{eq:shift-mgf-reduced}
 \log \mathbb E \left[\exp\!\left(\pm\lambda\left(X_\pm-1\right)\right)\right] \le C_0K^2L\lambda^2
\end{equation}
for all $0\leq\lambda \leq 1/(C_0K^2L)$ and some universal constant $C_0>0$.

\subsection{Reduction to sub-exponentiality and two mean bounds}

\begin{lemma}[{Jeong et al.~\cite[equation~(2.4) and Remark~2.2]{jeong2022subgaussian}}]
\label{lem:subexponential-mgf}
Let $K\geq1$, $L=\log(eK)$ and $C>0$. Suppose that a real random variable $Y$ satisfies
\[
    \E[Y]=0,\qquad \E[|Y|]\leq4,\qquad \|Y\|_{\psi_1}\leq CK^2.
\]
Then for all sufficiently large $C_0$ (depending only on $C$),
\[
    \log\E[e^{\lambda Y}]\leq C_0K^2L\lambda^2
    \qquad\text{whenever }|\lambda|\leq1/(C_0K^2L).
\]
\end{lemma}
To prove \eqref{eq:shift-mgf-reduced}, we argue that it suffices to show that for some universal constant $C$,
\begin{equation}\label{eq:shift-norm-mean}
    \|X_\pm\|_{\psi_1}\leq CK^2,\qquad \E[X_+]\leq1\leq\E[X_-].
\end{equation}
Indeed, $\E[X_-]\leq2\E[U]=2$ by the cap on $X_-$. For either sign, let
\[
    Y=X_\pm-\E[X_\pm].
\]
Then $\E[Y]=0$ and
\[
    \E[|Y|]\leq2\E[X_\pm]\leq4,\qquad \text{ and }
    \|Y\|_{\psi_1}\leq2\|X_\pm\|_{\psi_1}\leq2CK^2,
\]
where the norm bound follows from the triangle inequality and Jensen's inequality. For $C_0$ sufficiently large and $0\leq\lambda\leq1/(C_0K^2L)$, the mean bounds in \eqref{eq:shift-norm-mean} and Lemma~\ref{lem:subexponential-mgf} applied with $2C$ in place of $C$ give
\[
    \log\E[e^{\pm\lambda(X_\pm-1)}]
    \leq\log\E[e^{\pm\lambda Y}]
    \leq C_0K^2L\lambda^2.
\]

\subsection{A key inequality between \texorpdfstring{$U$, $\Delta_+$ and $\Delta_-$}{U, Δ+ and Δ-}}

For $s\geq0$, let
\[
    R_s=(R^{-1}+sI)^{-1},\qquad
    V_s=a^TR_sa+\frac{a^TR_s^2a}{\|R\|_F},\qquad
    V=V_0=a^TRa+\|R\|_F U.
\]
We claim that
\begin{equation}\label{eq:shift-comparison}
    (1-V_s)\Delta_+\leq U\leq(1+V)\Delta_-
    \qquad\text{for }0\leq s\leq\Delta_+.
\end{equation}
The motivation for the definition of $V_s$ is that, in the case $s=0$, we have
\[
    V\leq K^2\varepsilon\quad\Longrightarrow\quad X_+\leq U\leq X_-\leq2U,
\]
so the bounds in \eqref{eq:shift-norm-mean} would follow from $\|U\|_{\psi_1} \lesssim K^2 $ and $\E[U] = 1$ if the comparison held almost surely. Sadly, a proof using this directly doesn't appear to be any simpler than what follows, so we mention it just for motivation.

\paragraph{Showing $(1-V_s)\Delta_+\leq U$.}
In an orthonormal eigenbasis of $R$, the diagonal entries of $R_s=R(I+sR)^{-1}$ and $R_s^2$ decrease with $s$. Thus $V_s$ is nonincreasing, so $(1-V_s)\Delta_+$ is largest at the right endpoint of $[0,\Delta_+]$.

Take $s=\Delta_+$. By definition of $\Delta_+$, we have $\tr((R_s^{-1}-aa^T)^{-1})=\tr(R)$. Applying the Sherman--Morrison formula to the left-hand side, as in Srivastava and Vershynin~\cite[Lemma~3.3]{srivastava2013covariance}, gives
\[
    \frac{a^TR_s^2a}{1-a^TR_sa}
    =\tr(R)-\tr(R_s)=s\tr(RR_s).
\]
The last equality follows from $R-R_s=sRR_s$ (by the resolvent identity). To obtain an upper bound on $s(1-a^TR_sa)$, we need a lower bound on $\tr(RR_s)$. Since $R\preceq\|R\|_F I$, we have
\[
    R_s\succeq\frac{R}{1+s\|R\|_F}
    \qquad\text{and hence}\qquad
    \tr(RR_s)\geq\frac{\tr(R^2)}{1+s\|R\|_F}
    =\frac{\|R\|_F^2}{1+s\|R\|_F}.
\]
Substituting this bound into the trace identity yields
\[
    s(1-a^TR_sa)
    =\frac{a^TR_s^2a}{\tr(RR_s)}
    \leq (1+s\|R\|_F)\frac{a^TR_s^2a}{\|R\|_F^2}.
\]
Subtracting $s a^TR_s^2a/\|R\|_F$ from both sides, we recognise $V_s$ on the left. Since $R_s^2\preceq R^2$, we conclude that
\[
    s(1-V_s)\leq\frac{a^TR_s^2a}{\|R\|_F^2}
    \leq\frac{a^TR^2a}{\|R\|_F^2}=U.
\]

\paragraph{Showing $U\leq(1+V)\Delta_-$.}
Using $V=a^TRa+\|R\|_F U$, we can rewrite the claim as
\begin{equation}\label{eq:shift-comparison-minus}
    (1-\Delta_-\|R\|_F)U\leq\Delta_-(1+a^TRa).
\end{equation}
This is immediate if $\Delta_-\|R\|_F\geq1$, so we may assume that $\Delta_-\|R\|_F<1$.

Let $\widetilde R=(R^{-1}+aa^T)^{-1}$. This time we apply the rank-one update first. By the Sherman--Morrison formula, the decrease in trace is
\[
    \tr(R)-\tr(\widetilde R)
    =\frac{a^TR^2a}{1+a^TRa}
    =\frac{\|R\|_F^2 U}{1+a^TRa}.
\]
By the definition of $\Delta_-$, $\tr(R) = \tr\left((\widetilde R^{-1}-\Delta_- I)^{-1}\right)$. By the resolvent identity,
\begin{align*}
    \tr(R)-\tr(\widetilde R)
    &=\tr\bigl((\widetilde R^{-1}-\Delta_- I)^{-1}-\widetilde R\bigr)\\
    &=\Delta_-\tr\bigl(\widetilde R^2(I-\Delta_-\widetilde R)^{-1}\bigr).
\end{align*}
Since $0\prec\widetilde R\preceq R\preceq\|R\|_F I$, we have $(I-\Delta_-\widetilde R)^{-1}\preceq I/(1-\Delta_-\|R\|_F)$. Applying this bound to the second expression for the trace difference and using $\|\widetilde R\|_F\leq\|R\|_F$ gives
\[
    \frac{\|R\|_F^2 U}{1+a^TRa}
    \leq\frac{\Delta_-\|\widetilde R\|_F^2}{1-\Delta_-\|R\|_F}
    \leq\frac{\Delta_-\|R\|_F^2}{1-\Delta_-\|R\|_F}.
\]
From this follows \eqref{eq:shift-comparison-minus}.

\newpage

\subsection{An exponential moment bound for \texorpdfstring{$V_s$}{Vs}}

The following result helps us to bound $\|X_+\|_{\psi_1}$ and the expectations of $X_-$ and $X_+$.

\begin{lemma}[{Hsu, Kakade and Zhang~\cite[Remark~2.3]{hsu2012tail}}]
\label{lem:quadratic-mgf}
Let $K>0$ and let $a\in\mathbb R^n$ be a centred random vector with $\|a\|_{\mathrm{sg}}\leq K$. Suppose that $B\in\mathbb R^{n\times n}$ is deterministic and positive semidefinite. Then for every $\lambda\geq0$ such that $2\lambda K^2\|B\|_2<1$,
\[
    \log\E[e^{\lambda a^TBa}]
    \leq \lambda K^2\tr(B)
    +\frac{\lambda^2K^4\|B\|_F^2}{1-2\lambda K^2\|B\|_2}.
\]
\end{lemma}

For $s\geq0$, let
\[
    q_s=\frac{1}{\|R\|_F}+\frac{s}{2},\qquad
    B=q_s\left(R_s+\frac{R_s^2}{\|R\|_F}\right).
\]
Then $a^TBa=q_sV_s$ and $0\preceq B\preceq2q_sR_s\preceq2I$ since $R_s^{-1}\succeq q_sI$. Lemma~\ref{lem:quadratic-mgf} with $\lambda=1/(6K^2)$ gives
\begin{align*}
    6\log\E[e^{q_sV_s/(6K^2)}]
    &\leq\tr(B)+\frac{\|B\|_F^2}{6-2\|B\|_2}
    \leq\tr(B)+\tfrac12\|B\|_F^2\\
    &\leq q_s\left(\tr(R_s+sR_s^2)+3\frac{\|R_s\|_F^2}{\|R\|_F}\right)
    \leq q_s\bigl(\tr(R)+3\|R\|_F\bigr),
\end{align*}
where we used $\|B\|_F\leq2q_s\|R_s\|_F$, $2q_s=2/\|R\|_F+s$ and $R_s+sR_s^2\preceq R_s+sRR_s=R$. Since $\tr(R)+C_0L\|R\|_F\leq\varepsilon$ and $q_s\|R\|_F\geq1$, it follows for $C_0\geq3$ that
\begin{equation}\label{eq:V-mgf}
    \log\E\left[\exp\!\left(\frac{q_s(V_s-K^2\varepsilon)}{6K^2}\right)\right]
    \leq q_s\|R\|_F\frac{3-C_0L}{6}
    \leq\frac{3-C_0L}{6}.
\end{equation}

For the two mean bounds, set $\eta=q_0/(12K^2)=1/(12K^2\|R\|_F)$. If $W\geq0$ and $\|W\|_{\psi_1}\leq CK^2$, then $\E[W^2]\leq4C^2K^4$ by $x^2\leq2e^x$ for $x\geq0$. Thus Cauchy--Schwarz and \eqref{eq:V-mgf} at $s=0$ give
\begin{equation}\label{eq:weighted-V-mgf}
    \E\bigl[W e^{\eta(V-K^2\varepsilon)}\bigr]
    \leq\sqrt{\E[W^2]}\,e^{(3-C_0L)/12}
    \leq2CK^2 e^{(3-C_0L)/12}\leq1.
\end{equation}
The last inequality holds for $C_0$ sufficiently large depending only on $C$, since $L=1+\log K$. We also take $C_0\geq24$ so that $\tfrac12\eta K^2\varepsilon=\varepsilon/(24\|R\|_F)\geq C_0L/24\geq1$.

\subsection{Bounds for \texorpdfstring{$X_-$}{X-}}

\paragraph{Showing $\|X_-\|_{\psi_1}\lesssim K^2$.}
Since $X_-\leq2U$, we have
\[
    \|X_-\|_{\psi_1}\leq2\|U\|_{\psi_1}\lesssim K^2.
\]

\paragraph{Showing $\E[X_-]\geq1$.}
We claim that
\[
    \eta(1+K^2\varepsilon)(U-X_-)
    \leq X_-\bigl(e^{\eta(V-K^2\varepsilon)}-1\bigr).
\]
If $X_-=(1+K^2\varepsilon)\Delta_-$, then $U\leq(1+V)\Delta_-$ by \eqref{eq:shift-comparison}. Thus the left-hand side is at most $\eta(V-K^2\varepsilon)X_-$, and the claim follows from $1+x\leq e^x$. If $X_- = U(1+K^2\varepsilon)/(1+\tfrac12K^2\varepsilon)$, then the left-hand side equals $-\tfrac12\eta K^2\varepsilon X_-\leq-X_-$, so the claim also holds in this case.

Taking expectations and using $\E[U]=1$ and \eqref{eq:weighted-V-mgf} with $W=X_-$ gives
\[
    \eta(1+K^2\varepsilon)(1-\E[X_-])\leq1-\E[X_-].
\]
Since $\eta(1+K^2\varepsilon)>1$, we obtain $\E[X_-]\geq1$.

\subsection{Bounds for \texorpdfstring{$X_+$}{X+}}

If $K^2\varepsilon\geq1$, then $X_+=0$. We therefore assume that $K^2\varepsilon<1$.

\paragraph{Showing $\|X_+\|_{\psi_1}\lesssim K^2$.}
Fix $t>0$ and set $s=t/(1-K^2\varepsilon)$. If $X_+>t$ and $U\leq t/2$, then $\Delta_+>s$ since the floor on $X_+$ is at most $U$. Hence \eqref{eq:shift-comparison} gives
\[
    s(V_s-K^2\varepsilon)=t-s(1-V_s)\geq t-\frac{s}{\Delta_+}U\geq t/2.
\]
Since $q_s\geq s/2$, Markov's inequality and \eqref{eq:V-mgf} now give
\begin{align*}
    \PP[X_+>t]
    &\leq\PP[U>t/2]+\PP[q_s(V_s-K^2\varepsilon)\geq t/4]\\
    &\leq\PP[U>t/2]+e^{-t/(24K^2)}.
\end{align*}
Thus $\|X_+\|_{\psi_1}\lesssim K^2$ by Vershynin~\cite[Proposition~2.7.1]{vershynin2018high}.

\paragraph{Showing $\E[X_+]\leq1$.}
The comparison now takes the form
\[
    \eta(1-K^2\varepsilon)(X_+-U)
    \leq X_+\bigl(e^{\eta(V-K^2\varepsilon)}-1\bigr).
\]
Indeed, if $X_+=(1-K^2\varepsilon)\Delta_+$, then \eqref{eq:shift-comparison} at $s=0$ gives $(1-V)\Delta_+\leq U$. The left-hand side is therefore at most $\eta(V-K^2\varepsilon)X_+$, and we again use $1+x\leq e^x$. At the floor the left-hand side equals $-\tfrac12\eta K^2\varepsilon X_+\leq-X_+$.

Taking expectations and using $\E[U]=1$ and \eqref{eq:weighted-V-mgf} with $W=X_+$ gives
\[
    \eta(1-K^2\varepsilon)(\E[X_+]-1)\leq1-\E[X_+].
\]
Since $\eta(1-K^2\varepsilon)>0$, we obtain $\E[X_+]\leq1$. This proves \eqref{eq:shift-norm-mean} and completes the proof of Lemma~\ref{lem:mgf_bound}. \qed

\section*{Acknowledgements}
\noindent We thank Timon Gutleb (Leeds) and Sheehan Olver (Imperial) for helpful discussions on Lean formalisation.

\section*{Statement on AI use}
\noindent Several months prior to the submission of this paper, we obtained tail bounds with explicit constants by hand, but they were too weak to publish. The intention was to publish them as supplementary material to \cite{lynch-davies2026sketching}. Later, we used OpenAI Codex (GPT-6--6.3) to obtain the sharper bounds in Theorem~\ref{thm.main}, which we recognised were a qualitative improvement upon the state of the art, rather than mere constant chasing. We spent considerable time and effort to write a human-readable proof to provide further value and have something worth reading by communities interested in random matrices.

No section of this paper was generated wholesale by Codex, but Codex was used interactively throughout the research and writing process to improve the final outcome. We generated many different proofs of our results using Codex, and they were all exceptionally difficult to read, poorly structured, and lacked proper attribution of the literature. We used Codex to produce slide presentations and interactive webpages to better explain the proofs to ourselves and we were eventually able to produce a concise and clear-structured argument that properly cites the literature it builds upon.

Codex generated the Lean formalisation of the proof of Theorem~\ref{thm.main} and of the other results available in the GitHub repository. However, the final Lean theorem statement for Theorem \ref{thm.main} was written by hand to ensure that it is short, comprehensible and faithful to the theorem as stated in this paper.

\newpage

\bibliographystyle{amsplain}
\bibliography{references}

\end{document}